\documentclass[11pt,reqno]{amsart}

\usepackage[T1]{fontenc}
\usepackage{lmodern}
\usepackage{microtype}
\usepackage{amsmath,amssymb,mathtools}
\usepackage{booktabs}
\usepackage{graphicx}
\usepackage{xcolor}
\usepackage[colorlinks=true,linkcolor=blue!55!black,citecolor=blue!55!black,urlcolor=blue!55!black]{hyperref}
\usepackage[nameinlink,capitalise]{cleveref}

\newtheorem{theorem}{Theorem}[section]
\newtheorem{proposition}[theorem]{Proposition}
\newtheorem{lemma}[theorem]{Lemma}
\newtheorem{corollary}[theorem]{Corollary}
\theoremstyle{definition}
\newtheorem{definition}[theorem]{Definition}
\newtheorem{example}[theorem]{Example}
\theoremstyle{remark}
\newtheorem{remark}[theorem]{Remark}

\newcommand{\N}{\mathbb N}
\newcommand{\A}{\mathcal A}
\newcommand{\one}{\mathbf 1}
\newcommand{\dimH}{\dim_{\mathrm H}}

\title[Hausdorff dimension of additive--multiplicative subshifts]{Hausdorff Dimension of Additive--Multiplicative Subshifts}

\author[J.-C. Ban]{Jung-Chao Ban}
\address{Department of Mathematical Sciences, National Chengchi University, Taipei 11605, Taiwan}
\address{Mathematics Division, National Center for Theoretical Sciences, National Taiwan University, Taipei 10617, Taiwan}
\email{jcban@nccu.edu.tw}

\author[G.-Y. Lai]{Guan-Yu Lai}
\address{Department of Natural Science, Center for General Education, Chang Gung University, Taoyuan 333323, Taiwan}
\email{gylai@cgu.edu.tw}

\author[Yu-Liang Wu]{Yu-Liang Wu}
\address{Department of Mathematics, Technion, Haifa, Israel}
\email{yuliangwu@campus.technion.ac.il}

\date{December 16, 2026}

\begin{document}

\begin{abstract}
We study the Hausdorff dimension of the set $X_R$ of sequences on $m$ symbols that satisfy $(x_n,x_{n+1},x_{2n})\in R$ for every $n\ge1$. If $R\ne\varnothing$ and a symbol $\ast$ satisfies the replacement property, fixing $x_{Lk}=\ast$ for all $k\ge1$ reduces the dimension by at most $1/L$ for every integer $L\ge2$ in the standard prefix metric. For even $L$, we encode the tail of each restricted sequence as a point of a binary Markov tree-shift with direction-dependent transitions. The initial symbols determine the admissible root labels. We obtain a spectral and variational formula for the Hausdorff dimension of the tree-shift in the breadth-first prefix metric when its geometric-mean operator has a positive eigenpair and the induced average transition matrix is primitive. If these spectral hypotheses hold at every $L=2^r$, $r\ge1$, with eigenvalue $\lambda_L$, then $\log\lambda_L/(L\log m)$ converges monotonically to $\dimH X_R$ as $r\to\infty$.
\end{abstract}

\maketitle

\section{Introduction}
\subsection{Historical background}
Let $\N=\{1,2,\ldots\}$, let $\A$ be a finite alphabet of cardinality $m\ge2$, and let $R\subseteq\A^3$ be a set of allowed triples. The additive--multiplicative subshift associated with $R$ is
\begin{equation}\label{eq:XR}
 X_R=\{x\in\A^\N:(x_n,x_{n+1},x_{2n})\in R\text{ for every }n\ge1\}.
\end{equation}
For two sequences $x,y$ on a finite alphabet, write $\ell(x,y)$ for the length of their longest common prefix, with $\ell(x,x)=\infty$. We study the Hausdorff dimension of $X_R$ in the prefix metric
\begin{equation}\label{eq:sequence-metric}
 d(x,y)=m^{-\ell(x,y)},
\end{equation}
where $m^{-\infty}=0$. The terminology follows the literature on multiplicative subshifts \cite{BanHuLin2019,KPS2012}, although $X_R$ need not be invariant under the usual shift.

When the rule involves only $x_n$ and $x_{2n}$, the constraints act independently along the chains $i,2i,4i,\ldots$ with $i$ odd. These chains partition $\N$, since every positive integer has a unique representation $2^ji$ with $i$ odd and $j\ge0$. The multiplicative golden mean shift $X_2$ consists of the binary sequences satisfying $x_nx_{2n}=0$ for every $n\ge1$. In their study of multiple ergodic averages, Fan, Liao and Ma \cite{FanLiaoMa2012} used this decomposition to compute the Minkowski dimension of $X_2$. Kenyon, Peres and Solomyak \cite{KPS2011,KPS2012} computed its Hausdorff dimension, proved that it is strictly smaller than its Minkowski dimension, and established a variational principle for a broader class of multiplicative subshifts.

This decomposition into multiplicative orbits also underlies the multifractal analysis of averages along geometric progressions. Fan, Schmeling and Wu \cite{FanSchmelingWu2016} developed a nonlinear thermodynamic formalism for these averages on symbolic spaces. Fan, Liao and Wu \cite{FanLiaoWu2018} determined the corresponding spectra for locally constant functions on linear cookie-cutter systems. In higher dimensions, Brunet \cite{Brunet2023} computed the Hausdorff and Minkowski dimensions of self-affine sponges defined by multiplicative constraints on a product alphabet. For systems indexed by $\N^d$, Ban, Hu and Lai studied entropy \cite{BanHuLai2021} and Hausdorff dimension \cite{BanHuLai2024}.

In $X_R$, the dependence on $x_{n+1}$ can couple distinct multiplicative orbits even in one dimension. Ban, Hu and Lin \cite{BanHuLin2019} obtained convergent upper and lower bounds for the spatial entropy of coupled systems, including the binary system defined by $x_nx_{2n}=0$ and $x_nx_{n+1}=0$. In \eqref{eq:XR}, a single rule may link all three coordinates. For example, $x_nx_{n+1}x_{2n}=0$ forces $x_{n+1}=0$ whenever $x_n=x_{2n}=1$. For $X_2$, the exponential growth rate of admissible word counts, measured in base two, gives the Minkowski dimension, which strictly exceeds its Hausdorff dimension. To determine $\dimH X_R$, we therefore need estimates for covers by cylinders of varying lengths.

\subsection{The Hausdorff dimension of \texorpdfstring{$X_R$}{XR}}
We approximate $X_R$ by fixing every $L$th symbol. Assume that $R\ne\varnothing$ and that $\ast\in\A$ satisfies the replacement property of Definition~\ref{def:replacement}. The replacement property permits the substitutions needed to fix the boundary symbols of the blocks. Replacing every $L$th symbol by $\ast$ then maps $X_R$ onto the subsystem $X_R^{[L]}$ in \eqref{eq:fixed-system}.
For even $L\ge2$, we read the tail starting at position $L$ in blocks of length $L$. These blocks label a binary tree in breadth-first order. The first $L-1$ symbols restrict the choice of root label. Two labellings are at distance $e^{-\ell}$ if their longest common prefix in this order has length $\ell$. Let $D_L$ in \eqref{eq:DL} denote the largest Hausdorff dimension of a nonempty root cylinder compatible with some initial word. Theorem~\ref{thm:arithmetic-tree} gives
\[
 \dimH X_R^{[L]}=\frac{D_L}{L\log m},\qquad
 0\le\dimH X_R-\dimH X_R^{[L]}\le\frac1L.
\]
Since $X_R^{[L]}\subseteq X_R^{[2L]}$, the dimensions of these subsystems converge monotonically to $\dimH X_R$ along $L=2^r$. This convergence requires no spectral assumptions.

To compute $D_L$, we establish a spectral and variational formula for the Markov tree-shift $\mathcal T_d(A_0,\ldots,A_{d-1})$ on a finite alphabet $\mathcal S$, where $d\ge2$. Each zero--one matrix $A_i$ specifies the allowed transitions from a parent to its $i$th child. The geometric-mean operator $\mathcal G$ in \eqref{eq:G} combines the $d$ directional matrix actions with equal weights. Its Collatz--Wielandt quantity is denoted by $\rho(\mathcal G)$ in \eqref{eq:rhoCW}.
Suppose $\mathcal G(v)=\lambda v$ for some $v>0$ and $\lambda>0$. The eigenvector induces the transition matrices $P_i^v$ in \eqref{eq:transition-matrices}. If their average $Q^v$ is primitive, Theorem~\ref{thm:directional-dimension} gives
\[
\begin{aligned}
 \dimH\mathcal T_d(A_0,\ldots,A_{d-1})&=\log\lambda=\log \rho(\mathcal G)\\
 &=\max_{(\pi,P)\in\mathcal M_d}\frac1d\sum_{i=0}^{d-1}\sum_{a\in\mathcal S}\pi_a\mathrm H(P_i(a,\cdot)).
\end{aligned}
\]
Here $\mathrm H$ denotes Shannon entropy, and $\mathcal M_d$ is the set of stationary pairs $(\pi,P)$ described by \eqref{eq:stationarity}, with $P=(P_0,\ldots,P_{d-1})$ supported on the allowed transitions. In particular, $\pi$ is stationary for the average transition matrix $d^{-1}\sum_i P_i$, not necessarily for each $P_i$. Every root cylinder has the same dimension as the tree-shift itself.

For $X_R^{[L]}$, the relation $R$ determines two transition matrices $A_0^{(L)}$ and $A_1^{(L)}$, one for each half of a block. Let $\mathcal G_L$ be their geometric-mean operator as in Corollary~\ref{cor:block-length}. Under the hypotheses of Theorem~\ref{thm:directional-dimension} at length $L$, with positive eigenpair $(\lambda_L,v_L)$ for $\mathcal G_L$, we have $D_L=\log\lambda_L$. Combining \eqref{eq:mainA-identity} with $D_L=\log\lambda_L$ and the bounds in Corollary~\ref{cor:block-length} gives
\[
 \dimH X_R^{[L]}=\frac{\log\lambda_L}{L\log m},\qquad
 \frac{\log\lambda_L}{L\log m}\le\dimH X_R\le\frac{\log\lambda_L}{L\log m}+\frac1L.
\]
If these hypotheses hold at every dyadic length $L=2^r$, $r\ge1$, then \eqref{eq:mainA-limit} gives the exact formula
\[
 \dimH X_R=\lim_{r\to\infty}\frac{\log\lambda_{2^r}}{2^r\log m}
 =\sup_{r\ge1}\frac{\log\lambda_{2^r}}{2^r\log m}.
\]

\subsection{The connection with tree-shifts}\label{subsec:tree-connection}
\begin{figure}[htbp]
\centering
\includegraphics[width=\textwidth]{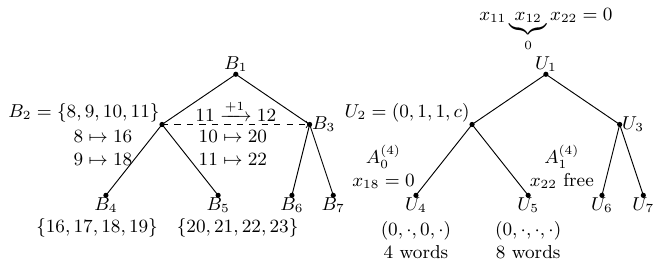}
\caption{The rule $x_nx_{n+1}x_{2n}=0$ with blocks of length four. Solid edges represent doubling. Fixing $x_{4j}=0$ removes the dashed link from $11$ to $12$. Each dot in a child word denotes a freely chosen binary digit.}
\label{fig:intro-block-tree}
\end{figure}

For the binary relation $R_{111}=\{0,1\}^3\setminus\{(1,1,1)\}$, the rule $x_nx_{n+1}x_{2n}=0$ links $x_9$ and $x_{10}$ across two doubling chains. For $L=4$, both indices lie in the block $B_2=\{8,9,10,11\}$ shown in Figure~\ref{fig:intro-block-tree}. Doubling the first two indices of $B_2$ leads to $B_4$ and doubling the last two leads to $B_5$. In general, let $B_k=\{Lk,\ldots,Lk+L-1\}$ for $k\ge1$. For $n=Lk+s$ with $0\le s<L$,
\begin{equation}\label{eq:block-identity}
 2n=L\left(2k+\left\lfloor\frac{2s}{L}\right\rfloor\right)+(2s\bmod L).
\end{equation}
Thus $B_k$ has two children, $B_{2k}$ and $B_{2k+1}$. For a sequence $x$, write
\begin{equation}\label{eq:tail-block}
 U_k=(x_{Lk},\ldots,x_{Lk+L-1})
\end{equation}
for the word on $B_k$, with coordinates $(U_k)_t=x_{Lk+t}$ for $0\le t<L$.

Only the last index of a block has its successor in the next block. At $n=11$, the rule $x_{11}x_{12}x_{22}=0$ links $B_2$, $B_3$ and $B_5$. Fixing $x_{12}=0$ makes this rule automatic.

In the right panel, we fix $x_{4j}=0$ for all $j$ and take $U_2=(0,1,1,c)$ with $c\in\{0,1\}$. Since $x_9=x_{10}=1$, the left child $U_4$ must have $x_{18}=0$. The right child $U_5$ is free apart from its initial zero, since $x_{20}=0$ and $x_{12}=0$ satisfy the rules at $10$ and $11$, respectively. Each of the four admissible words for $U_4$ can be paired with any of the eight for $U_5$.

For any even $L$, fixing $x_{Lj}=\ast$ for all $j\ge1$ likewise removes the dependence on the next block. For a given parent word $U_k$, the matrices $A_0^{(L)}$ and $A_1^{(L)}$ impose separate conditions on $U_{2k}$ and $U_{2k+1}$, respectively. These rules define a Markov tree-shift \cite{AubrunBeal2012,BanChang2017}.

Petersen and Salama \cite{PetersenSalama2018} defined tree entropy by counting patterns through complete generations. Our earlier dimension formula \cite{BanLaiWu2025} applies to irreducible Markov hom tree-shifts with a common transition rule and a metric based on complete generations. For $X_R$, the rules may differ by direction, and a prefix may end within a generation. A prefix ending at $U_5$, for instance, contains $U_4$ and $U_5$ but neither $U_6$ nor $U_7$.

For the binary rule above, the all-zero block can be a parent or a child of any admissible block in either direction. By Lemma~\ref{lem:common-state}, the spectral hypotheses hold for every even $L$. At $L=4$, Example~\ref{ex:R111-L4} gives $\lambda_4=4+2\sqrt3$, so the restricted dimension is $\log(4+2\sqrt3)/(4\log2)$, within $1/4$ of $\dimH X_{R_{111}}$.

\subsection{Proof strategy and organization}
Fixing every $L$th symbol overwrites exactly $\lfloor N/L\rfloor$ positions in a prefix of length $N$. Each restricted prefix thus has at most $m^{\lfloor N/L\rfloor}$ preimages of the same length. Applying this bound to each cylinder in a cover gives the error $1/L$ in Theorem~\ref{thm:arithmetic-tree}. Once the first $L-1$ symbols are fixed, reading the labels in breadth-first order recovers the sequence. This gives the factor $1/(L\log m)$, as each label represents $L$ symbols.

The proof of Theorem~\ref{thm:directional-dimension} considers prefixes of arbitrary length. In breadth-first order, the $d$ child directions occur with equal limiting frequency, which accounts for the geometric mean in $\mathcal G$. For the upper bound, a Frostman measure \cite[Theorem~8.17]{Mattila1995} relates dimension to prefix entropy. A subsequential limit of the Ces\`aro averages of the parent--child distributions yields a pair in $\mathcal M_d$. Its mean entropy is at least the lower limit of the normalized prefix entropies and at most $\log\lambda$. For the lower bound, the eigenvector defines a Markov measure with entropy rate $\log\lambda$. A law of large numbers gives the decay of cylinder probabilities for each fixed root label. The mass-distribution principle then gives the matching Hausdorff lower bound.

Section~\ref{sec:main} presents the main results and the binary example. Sections~\ref{sec:arithmetic-proof} and~\ref{sec:directional-proof} prove the approximation theorem and the dimension formula, respectively. Section~\ref{sec:conclusion} discusses the approximation error and the remaining boundary problem. Appendix~\ref{app:odd-blocks} treats odd block lengths, and Appendix~\ref{app:intro-numerical} gives independently verifiable numerical bounds.

\section{Preliminaries and main results}\label{sec:main}

We use the alphabet, relation and prefix metric in \eqref{eq:XR} and
\eqref{eq:sequence-metric}. In this metric, $\dimH\A^{\N}=1$.
For a finite word $w$, write $[w]$ for the cylinder of sequences beginning
with $w$ in the sequence space under consideration. All logarithms are natural.

\subsection{Block decomposition and the induced tree structure}

Let $L\ge2$ and write $n=Lk+s$ with $0\le s<L$.  By
\eqref{eq:block-identity}, the doubling image of the $k$th block lies in the
two blocks indexed by $2k$ and $2k+1$.  Hence the multiplicative part of the
rule becomes a binary tree on block indices.  The successor relation stays
inside a block except at its right endpoint.  Its internal constraints can
therefore be incorporated into the block state, and the only additive
interaction between distinct blocks occurs at their common boundary.  The
following assumption allows those boundary coordinates to be fixed
periodically.

Put
\[
\begin{aligned}
 \mathcal P_R&=\{(a,b)\in\A^2:\exists c\in\A,\ (a,b,c)\in R\},\\
 \mathcal Q_R&=\{c\in\A:\exists a,b\in\A,\ (a,b,c)\in R\}.
\end{aligned}
\]

Fix a symbol $\ast\in\A$.
\begin{definition}[Replacement property]\label{def:replacement}
We say that $\ast$ satisfies the replacement property if
\begin{equation}\label{eq:replacement}
\begin{aligned}
 (a,b,c)\in R&\Longrightarrow(a,\ast,c)\in R,\\
 (a,b,c)\in R&\Longrightarrow(a,b,\ast)\in R,\\
 (a,b,c)\in R&\Longrightarrow(\ast,b,\ast)\in R.
\end{aligned}
\end{equation}
\end{definition}

For this fixed symbol $\ast$ and $L\ge2$, define the periodically fixed
subsystem
\begin{equation}\label{eq:fixed-system}
 X_R^{[L]}=\{x\in X_R:x_{Lk}=\ast\text{ for every }k\ge1\}.
\end{equation}
For a block $u=(u_0,\ldots,u_{L-1})\in\A^L$ put
\[
 \widetilde u=(u_0,\ldots,u_{L-1},\ast).
\]
For any $L\ge2$ and $i\in\{0,1\}$, set
\begin{equation}\label{eq:block-index-sets}
\begin{gathered}
 I_{L,i}=\{s\in\mathbb Z:0\le s<L,\ iL\le2s<(i+1)L\},\\
 J_{L,i}=\{2s-iL:s\in I_{L,i}\}.
\end{gathered}
\end{equation}
For even $L=2M$, we have $I_{L,0}=\{0,\ldots,M-1\}$,
$I_{L,1}=\{M,\ldots,L-1\}$ and $J_{L,0}=J_{L,1}=J_L$, where
$J_L=\{0,2,\ldots,L-2\}$. We now assume $L=2M$ is even for the finite block model below. Appendix~\ref{app:odd-blocks} treats odd block lengths.
The finite block alphabet is
\begin{equation}\label{eq:block-alphabet}
 \mathcal E_L
 =\left\{u\in\A^L:
 \begin{array}{l}
 u_0=\ast,\quad (\widetilde u_s,\widetilde u_{s+1})\in\mathcal P_R
 \text{ for }0\le s<L,\\
 u_t\in\mathcal Q_R\text{ for }t\in J_L
 \end{array}
 \right\}.
\end{equation}
The successor pairs include $(u_{L-1},\ast)$, where $\ast$ is the first symbol of the next block. The condition on $u_t$ records the coordinates that occur as the third entry of a defining triple. These conditions exclude only words that cannot occur as aligned blocks $U_k$ in $X_R^{[L]}$.  The coupling between a parent and its
two children is imposed by the matrices below.
Write $\mathbf 1_R$ for the indicator of $R$.  For $i=0,1$ define a
zero--one matrix on $\mathcal E_L$ by
\begin{equation}\label{eq:block-matrices}
 A_i^{(L)}(u,v)
 =\prod_{s\in I_{L,i}}
 \mathbf 1_R\bigl(\widetilde u_s,\widetilde u_{s+1},v_{2s-iL}\bigr).
\end{equation}
The indexing in \eqref{eq:block-matrices} follows from \eqref{eq:block-identity}. The two halves of a parent block correspond to the children $2k$ and $2k+1$, respectively.

Let $d\ge2$ and let
$A_0,\ldots,A_{d-1}$ be zero--one matrices on a finite state set
$\mathcal S$.  In breadth-first order the $i$th child of vertex $k$ is
\[
 \chi_i(k)=d(k-1)+i+2.
\]
Define
\begin{equation}\label{eq:directional-shift}
 \mathcal T_d(A_0,\ldots,A_{d-1})
 =\{y\in\mathcal S^{\N}:A_i(y_k,y_{\chi_i(k)})=1
 \text{ for all }k\ge1,\ 0\le i<d\}.
\end{equation}
Via the breadth-first enumeration, this is a Markov tree-shift with
possibly different transition matrices in different directions
\cite{AubrunBeal2012,BanChang2017}. We equip it with the prefix metric
\begin{equation}\label{eq:tree-metric}
 d'(y,z)=e^{-\ell(y,z)},
\end{equation}
where $\ell$ is applied to the sequence of breadth-first labels and $e^{-\infty}=0$.
For the binary model defined by \eqref{eq:block-matrices}, put
\[
 \mathcal T^{(L)}=\mathcal T_2(A_0^{(L)},A_1^{(L)}),\qquad
 \mathcal T^{(L)}_u=\{y\in\mathcal T^{(L)}:y_1=u\}
 \quad(u\in\mathcal E_L).
\]
The first $L-1$ sequence coordinates are not part of the tail block tree, so
we retain them as finite boundary data.  For any $L\ge2$, $r=(r_1,\ldots,r_{L-1})\in\A^{L-1}$ and $u\in\A^L$,
write $ru$ for their concatenation, indexed from $1$ to $2L-1$. Thus
\begin{equation}\label{eq:boundary-word}
 (ru)_j=r_j\quad(1\le j<L),\qquad
 (ru)_{L+t}=u_t\quad(0\le t<L).
\end{equation}
For even $L$, set
\begin{equation}\label{eq:boundary-pairs}
 \mathcal B_L
 =\left\{(r,u)\in\A^{L-1}\times\mathcal E_L:
 ((ru)_k,(ru)_{k+1},(ru)_{2k})\in R
 \text{ for }1\le k<L\right\}.
\end{equation}
The extendable root blocks are
\begin{equation}\label{eq:extendable}
 \mathcal E_L^\partial
 =\{u\in\mathcal E_L:\exists r\text{ with }(r,u)\in\mathcal B_L
 \text{ and }\mathcal T^{(L)}_u\ne\varnothing\}.
\end{equation}
Under the assumptions that $R\ne\varnothing$ and $\ast$ satisfies the
replacement property, applying the third and then the first implication in
\eqref{eq:replacement} to any element of $R$ gives
$(\ast,\ast,\ast)\in R$.  Hence the constant sequence belongs to
$X_R^{[L]}$ and $\mathcal E_L^\partial$ is nonempty.  Whenever $\mathcal E_L^\partial$ is nonempty, define
\begin{equation}\label{eq:DL}
 D_L=\max_{u\in\mathcal E_L^\partial}\dimH\mathcal T^{(L)}_u,
\end{equation}
where every tree dimension is taken with respect to
\eqref{eq:tree-metric}.

\begin{theorem}[Approximation by finite tree models]\label{thm:arithmetic-tree}
Assume that $R\ne\varnothing$ and fix a symbol $\ast\in\A$ satisfying the replacement property. Use the same symbol for every $L$. For every even
$L\ge2$,
\begin{equation}\label{eq:mainA-identity}
 \dimH X_R^{[L]}=\frac{D_L}{L\log m}
\end{equation}
and
\begin{equation}\label{eq:mainA-error}
 0\le \dimH X_R-\frac{D_L}{L\log m}\le\frac1L.
\end{equation}
Consequently,
\begin{equation}\label{eq:mainA-limit}
 \dimH X_R
 =\lim_{r\to\infty}
 \frac{D_{2^r}}{2^r\log m}
 =\sup_{r\ge1}
 \frac{D_{2^r}}{2^r\log m}.
\end{equation}
\end{theorem}

Thus the arithmetic problem is reduced, with an explicit error, to the
Hausdorff dimension of finite tree models with direction-dependent transitions.  The proof is given in
Section~\ref{sec:arithmetic-proof}.

\subsection{Hausdorff dimension of the finite tree model}

Consider the Markov tree-shift in \eqref{eq:directional-shift} with the metric
\eqref{eq:tree-metric}.
For $z\in\mathbb R_{\ge0}^{\mathcal S}$ define
\begin{equation}\label{eq:G}
 \mathcal G(z)_a
 =\prod_{i=0}^{d-1}(A_i z)_a^{1/d}.
\end{equation}
The associated Collatz--Wielandt quantity is
\begin{equation}\label{eq:rhoCW}
 \rho(\mathcal G)
 =\inf_{z>0}\max_{a\in\mathcal S}\frac{\mathcal G(z)_a}{z_a}.
\end{equation}

For $v>0$ such that $(A_i v)_a>0$ for every $a$ and $i$, define
\begin{equation}\label{eq:transition-matrices}
 P_i^v(a,b)=\frac{A_i(a,b)v_b}{(A_i v)_a},\qquad
 Q^v=\frac1d\sum_{i=0}^{d-1}P_i^v.
\end{equation}
Suppose that, for some $v>0$ and $\lambda>0$,
\begin{equation}\label{eq:eigenvector}
 \mathcal G(v)=\lambda v.
\end{equation}
Since
$\mathcal G(v)_a=\lambda v_a>0$ is the geometric mean of the nonnegative
numbers $(A_i v)_a$, each $(A_i v)_a$ is positive.  Hence the transition matrices in \eqref{eq:transition-matrices} are well
defined.  The theorem below further assumes that the stochastic matrix $Q^v$ is
primitive.  This mixing assumption is used only in the probabilistic part of
the tree argument and is independent of the replacement property used for the
sequence system.

Let $\mathcal M_d$ be the set of pairs $(\pi,P)$ in which $\pi$ is a
probability vector and $P=(P_0,\ldots,P_{d-1})$ is a tuple of stochastic
matrices with $P_i(a,b)=0$ whenever $A_i(a,b)=0$, and such that
\begin{equation}\label{eq:stationarity}
 \pi=\frac1d\pi\sum_{i=0}^{d-1}P_i.
\end{equation}
For a probability vector $p$, write
$\mathrm H(p)=-\sum_b p_b\log p_b$, with the convention $0\log0=0$.

\begin{theorem}[Hausdorff dimension of the tree model]\label{thm:directional-dimension}
Assume that there exist $v>0$ and $\lambda>0$ satisfying
\eqref{eq:eigenvector}, and that the average transition matrix $Q^v$ in
\eqref{eq:transition-matrices} is primitive.  Then
\begin{align}\label{eq:mainB}
 \dimH\mathcal T_d(A_0,\ldots,A_{d-1})
 &=\log\lambda
 =\log\rho(\mathcal G)\notag\\
 &=\max_{(\pi,P)\in\mathcal M_d}
 \frac1d\sum_{i=0}^{d-1}\sum_{a\in\mathcal S}
 \pi_a\mathrm H(P_i(a,\cdot)).
\end{align}
Moreover every root cylinder has the same Hausdorff dimension.
\end{theorem}

Combining Theorems~\ref{thm:arithmetic-tree} and
\ref{thm:directional-dimension} gives the estimate at block length $L$ used below.

\begin{corollary}\label{cor:block-length}
Under the assumptions of Theorem~\ref{thm:arithmetic-tree}, let $L\ge2$ be even.
Let $\mathcal G_L$ be the operator \eqref{eq:G} associated with
$A_0^{(L)},A_1^{(L)}$.  Suppose that $\mathcal G_L$ has a positive eigenpair
\[
 \mathcal G_L(v_L)=\lambda_L v_L,
 \qquad v_L>0,\quad \lambda_L>0,
\]
and that the corresponding average transition matrix $Q^{v_L}$ is primitive.
Then
\begin{equation}\label{eq:block-length-bracket}
 \frac{\log\lambda_L}{L\log m}
 \le \dimH X_R
 \le
 \frac{\log\lambda_L}{L\log m}+\frac1L.
\end{equation}
\end{corollary}

\begin{remark}[Approximation error]\label{rem:rate}
The error bound $L^{-1}$ in \eqref{eq:mainA-error} is the density of the
coordinates fixed by the map $\Pi_L$ in the proof below.  Thus
Theorem~\ref{thm:arithmetic-tree} is primarily a convergence result:
it converts the arithmetic problem into finite tree problems with
direction-dependent transitions and proves convergence along $L=2^r$.  It should not be interpreted as an
efficient numerical scheme, since the block alphabet can grow exponentially in
$L$ while the a priori error decreases only as $L^{-1}$.
\end{remark}

\begin{remark}
A simple sufficient condition for the hypotheses of
Theorem~\ref{thm:directional-dimension} is the existence of a state
$o\in\mathcal S$ satisfying
\[
 A_i(a,o)=A_i(o,b)=1
 \qquad(a,b\in\mathcal S,\ 0\le i<d).
\]
The proof is included in Section~\ref{sec:directional-proof}.
\end{remark}

\begin{example}[The relation $x_kx_{k+1}x_{2k}=0$]\label{ex:R111-L4}
Let $\A=\{0,1\}$ and take the relation $R_{111}$ introduced in Section~\ref{subsec:tree-connection}. Then
\[
 X_{R_{111}}
 =\{x\in\{0,1\}^{\N}:x_kx_{k+1}x_{2k}=0\text{ for every }k\ge1\}.
\]
The symbol $\ast=0$ satisfies the replacement property.  Take
$L=4$ and fix $x_{4j}=0$.  A half-open block has the form
\[
 U_j=(x_{4j},x_{4j+1},x_{4j+2},x_{4j+3})=(0,a,b,c).
\]
Writing the four constraints corresponding to $4j+s$, $0\le s<4$, gives
\[
\begin{array}{c|c}
 s & (x_{4j+s},x_{4j+s+1},x_{2(4j+s)})\\ \hline
 0 &(0,a,(U_{2j})_0),\\
 1 &(a,b,(U_{2j})_2),\\
 2 &(b,c,(U_{2j+1})_0),\\
 3 &(c,0,(U_{2j+1})_2).
\end{array}
\]
The rows $s=0$ and $s=2$ have third coordinate $0$, while the row $s=3$
has second coordinate $0$.  Hence these three rows are always admissible, and
the only remaining restriction is
\[
 a=b=1\quad\Longrightarrow\quad (U_{2j})_2=0.
\]
This is the induced tree structure in its simplest form: the right child
is unrestricted, while the left child has one restriction only when the
parent satisfies $a=b=1$.

There are eight block states $(0,a,b,c)$.  Call the six states with
$(a,b)\ne(1,1)$ ordinary and the two states with $(a,b)=(1,1)$ special.
For a positive vector $z$ taking the value $z_0$ on the ordinary states and $z_1$ on the special states, put $W=6z_0+2z_1$. The weighted sum $(A_1^{(4)}z)_u$ equals $W$ for every parent $u$. The corresponding sum for $A_0^{(4)}$ equals $W$ for an ordinary parent and $4z_0$ for a special parent, since the latter has exactly four allowed ordinary children. Let $\mathcal G_4$ be the operator \eqref{eq:G} associated with $A_0^{(4)},A_1^{(4)}$. The eigenvalue equation $\mathcal G_4(z)=\lambda z$ reduces to
\[
 \lambda z_0=W,\qquad \lambda z_1=\sqrt{4z_0W}.
\]
With $r=z_1/z_0$, these equations become
\[
 \lambda=6+2r,\qquad \lambda r^2=4.
\]
Since $r>0$, the second equation gives $r=2/\sqrt\lambda$. Putting $s=\sqrt\lambda$ in the first equation gives $s^3=6s+4$.  Since
\[
 s^3-6s-4=(s+2)(s^2-2s-2),
\]
the unique positive solution is $s=1+\sqrt3$.  Thus the reduced equations
produce a positive eight-state eigenvector $v$ with eigenvalue
\begin{equation}\label{eq:R111-rho4}
 \lambda_4=4+2\sqrt3.
\end{equation}

Let $o=(0,0,0,0)$ be the all-zero block.  For every block state $u$ and
$i=0,1$, one has
\[
 A_i^{(4)}(u,o)=A_i^{(4)}(o,u)=1.
\]
Indeed, in the first case every third coordinate supplied by the child block is
$0$, while in the second case the parent contributes only zero pairs.  Hence
the condition of Lemma~\ref{lem:common-state} holds.  In particular the
average transition matrix associated with the positive eigenvector above is primitive.
Theorem~\ref{thm:directional-dimension} identifies
$\lambda_4=\rho(\mathcal G_4)$, and
Corollary~\ref{cor:block-length} gives
\begin{equation}\label{eq:R111-bound4}
 \frac{\log(4+2\sqrt3)}{4\log2}
 \le \dimH X_{R_{111}}
 \le \frac{\log(4+2\sqrt3)}{4\log2}+\frac14.
\end{equation}
\end{example}

\begin{remark}[The two hypotheses play different roles]\label{rem:hypotheses}
The replacement property in Definition~\ref{def:replacement} is used only in
the periodic restriction: it permits one coordinate in every block to be
replaced by $\ast$ without leaving $X_R$.  Proposition~\ref{prop:block-recoding}
is an exact recoding statement and does not use the replacement property.
For the tree model, the positive eigenpair yields the Collatz--Wielandt and
entropy identities in Lemma~\ref{lem:entropy-cw}, whereas primitivity of $Q^v$ is used
for the breadth-first law of large numbers and the lower Hausdorff bound.
\end{remark}

\section{Proof of the approximation theorem}\label{sec:arithmetic-proof}

The proof has two steps.  First, restricting every $L$th coordinate to
$\ast$ changes Hausdorff dimension by at most $1/L$.  Second, for the
restricted subsystem, the half-open blocks give an exact recoding by a binary
tree-shift.

\begin{proposition}[Periodic restriction]\label{prop:periodic-restriction}
Assume that $R\ne\varnothing$ and that $\ast$ satisfies the replacement property. For every $L\ge2$,
\begin{equation}\label{eq:periodic-error}
 0\le\dimH X_R-\dimH X_R^{[L]}\le\frac1L.
\end{equation}
If $L\mid L'$, then $X_R^{[L]}\subseteq X_R^{[L']}$.
\end{proposition}

\begin{proof}
The inclusion $X_R^{[L]}\subseteq X_R$ gives the left-hand inequality in
\eqref{eq:periodic-error}.  If $L\mid L'$, then every multiple of $L'$ is a
multiple of $L$, so every sequence satisfying the $L$-periodic restriction also
satisfies the $L'$-periodic restriction.  Hence
$X_R^{[L]}\subseteq X_R^{[L']}$.  It remains to prove the upper bound in
\eqref{eq:periodic-error}.

Define $\Pi_L:X_R\to\A^{\N}$ by
\[
 (\Pi_L(x))_j=
 \begin{cases}
 \ast,&L\mid j,\\
 x_j,&L\nmid j.
 \end{cases}
\]
We first verify that $\Pi_L(x)\in X_R$.  Fix $k\ge1$.  Starting from the
allowed triple $(x_k,x_{k+1},x_{2k})$, only those entries whose indices are
multiples of $L$ are overwritten. For even $L\ge4$, only three residue classes can be affected.  If $k\equiv0\pmod L$, the first and third entries are
replaced by $\ast$; if $k\equiv L/2\pmod L$, only the third entry is
replaced; and if $k\equiv-1\pmod L$, only the second entry is replaced.
These are exactly the third, second, and first implications in
\eqref{eq:replacement}, respectively.  When $L=2$, the first and third entries are overwritten for even $k$, while the classes $L/2$ and $-1$ coincide. For odd $k$ the second and third entries are both replaced, and admissibility follows by applying the first and second
implications in \eqref{eq:replacement} successively.  If $L$ is odd, the
condition $L\mid2k$ is equivalent to $L\mid k$, so the only possibilities
are replacement of the first and third entries together, or replacement of
the second entry alone. In all remaining residue classes the triple is unchanged. Thus every defining triple remains in $R$.
Consequently $\Pi_L(x)\in X_R^{[L]}$.  Since $\Pi_L$ is the identity on
$X_R^{[L]}$, it maps $X_R$ onto $X_R^{[L]}$.

We now compare dimensions.  Let $s>\dimH X_R^{[L]}$ and
$t>s+1/L$. For this covering argument, cylinders are taken in the full shift $\A^\N$. A cylinder of length $n$ has diameter $m^{-n}$, whereas its intersection with a subsystem has diameter at most $m^{-n}$. In the prefix ultrametric, a nonsingleton set has a longest common prefix of some finite length $n$. Two points of the set disagree at coordinate
$n+1$, so its diameter is exactly $m^{-n}$. It is contained in the cylinder
of that prefix, which has the same diameter. In a countable cover, each
singleton can instead be enlarged to a cylinder with arbitrarily small
$s$-cost, since $s>0$. Thus, given $N\ge1$ and $\varepsilon>0$, start
with a cover of $X_R^{[L]}$ of diameters at most $m^{-N}$ and total
$s$-cost less than $\varepsilon/2$. Enlarge the sets to cylinders as
above, choosing all lengths at least $N$ and allowing total extra cost
less than $\varepsilon/2$ for the singletons. This gives a cylinder cover
$([v_j])_j$ with lengths $n_j\ge N$ such that
\[
 \sum_j m^{-s n_j}<\varepsilon.
\]
Among the first $n_j$ coordinates, $\Pi_L$ overwrites exactly $\lfloor n_j/L\rfloor$ positions, namely those divisible by $L$. Each such position has at most $m$ possible original symbols. Therefore
$\Pi_L^{-1}([v_j])$ is covered by at most
$m^{\lfloor n_j/L\rfloor}$ cylinders of length $n_j$.  Lifting the cover
through $\Pi_L$ gives a cover of $X_R$ whose total $t$-cost is at most
\[
 \sum_j m^{\lfloor n_j/L\rfloor}m^{-t n_j}
 \le \sum_j m^{-(t-1/L)n_j}
 \le \sum_j m^{-s n_j}<\varepsilon.
\]
Since $N$ and $\varepsilon$ are arbitrary, $\mathcal H^t(X_R)=0$ and hence
$\dimH X_R\le t$.  Letting $t\downarrow s+1/L$ and then
$s\downarrow\dimH X_R^{[L]}$ proves \eqref{eq:periodic-error}.
\end{proof}

\begin{proposition}[Block recoding]\label{prop:block-recoding}
Let $L\ge2$ be even and assume $X_R^{[L]}\ne\varnothing$.  Then
\begin{equation}\label{eq:block-dimension-identity}
 \dimH X_R^{[L]}=\frac{D_L}{L\log m}.
\end{equation}
\end{proposition}

\begin{proof}
For $x\in X_R^{[L]}$ and $k\ge1$, take the half-open block $U_k$ in
\eqref{eq:tail-block}.
Its left endpoint is fixed, $(U_k)_0=\ast$, and its implicit terminal symbol is
$x_{L(k+1)}=\ast$.  We first check that every $U_k$ belongs to
$\mathcal E_L$.  For $0\le s<L$, the defining relation at $Lk+s$
contains the successor pair
$((\widetilde U_k)_s,(\widetilde U_k)_{s+1})$, so this pair belongs to
$\mathcal P_R$.  If $t\in J_L$, then $Lk+t$ is even.  Writing
$n=(Lk+t)/2$, the coordinate $(U_k)_t=x_{2n}$ occurs as the third entry of the
defining triple at $n$, and therefore $(U_k)_t\in\mathcal Q_R$.  Thus
$U_k\in\mathcal E_L$.

Next we identify all relations whose initial index is at least $L$.  Write
$n=Lk+s$ with $k\ge1$ and $0\le s<L$.  There is a unique
$i\in\{0,1\}$ such that $s\in I_{L,i}$, and then
\begin{equation}\label{eq:block-identity-proof}
 2n=L(2k+i)+(2s-iL).
\end{equation}
The first two entries of the defining triple at $n$ are
$(\widetilde U_k)_s$ and $(\widetilde U_k)_{s+1}$, while the third entry is
coordinate $2s-iL$ of the child block $U_{2k+i}$.  Hence the factor indexed by $s$ in $A_i^{(L)}(U_k,U_{2k+i})$ equals one precisely when $(x_n,x_{n+1},x_{2n})\in R$.  As $s$ ranges over $I_{L,0}\sqcup I_{L,1}$,
these factors account for every $0\le s<L$ exactly once.  Therefore all
relations with initial index at least $L$ are equivalent to
\[
 A_i^{(L)}(U_k,U_{2k+i})=1
 \qquad(k\ge1,\ i=0,1).
\]
It follows that
\[
 \Theta_L(x):=(U_k)_{k\ge1}\in\mathcal T^{(L)}.
\]

The relations with initial index smaller than $L$ are not encoded by the tail
block tree.  Put $r=(x_1,\ldots,x_{L-1})$ and $u=U_1$.  By definition,
these finitely many relations are precisely the conditions
$(r,u)\in\mathcal B_L$.  Since the block sequence extends from the
root $u$, we have $u\in\mathcal E_L^\partial$.

Conversely, let $(r,u)\in\mathcal B_L$ and let
$(U_k)_{k\ge1}\in\mathcal T^{(L)}_u$.  Define a sequence $x$ by
\[
 x_j=r_j\quad(1\le j<L),\qquad
 x_{Lk+t}=(U_k)_t\quad(k\ge1,\ 0\le t<L).
\]
The half-open intervals $[Lk,Lk+L)$ are pairwise disjoint, so this defines
$x$ uniquely.  Since every tree state lies in $\mathcal E_L$, we have
$(U_k)_0=\ast$ for all $k$, and therefore $x_{Lk}=\ast$.  The boundary
condition $(r,u)\in\mathcal B_L$ gives all defining relations with
initial index $1\le n<L$.  For $n\ge L$, write $n=Lk+s$ and choose the unique
$i$ with $s\in I_{L,i}$.  The edge condition
$A_i^{(L)}(U_k,U_{2k+i})=1$ contains the factor corresponding to this $s$. By \eqref{eq:block-identity-proof}, that factor equals one precisely when $(x_n,x_{n+1},x_{2n})\in R$. Since the product equals one, this relation holds.  Thus $x\in X_R^{[L]}$.

For a boundary pair $(r,u)\in\mathcal B_L$ with
$\mathcal T^{(L)}_u\ne\varnothing$, let
\[
 X_R^{[L]}(r,u)
 =\{x\in X_R^{[L]}:(x_1,\ldots,x_{L-1})=r,
 \ U_1=u\}.
\]
The preceding two constructions are inverse to each other, so
$\Theta_L$ restricts to a bijection
\[
 X_R^{[L]}(r,u)\longleftrightarrow\mathcal T^{(L)}_u.
\]

It remains to compare the metrics.  Take distinct $x,y$ in the same set $X_R^{[L]}(r,u)$ and put
$n=\ell(\Theta_L(x),\Theta_L(y))$.  The first $n$ tree labels agree and the
$(n+1)$st labels differ.  Since the boundary word $r$ is fixed, the original
sequences agree through the first $n$ tail blocks.  Let $t$ be the first coordinate at which the two words at vertex $n+1$ differ. Their initial symbols agree, so $1\le t\le L-1$ and $\ell(x,y)=L(n+1)+t-1$. In particular,
\[
 L(n+1)-1\le \ell(x,y)<L(n+2).
\]
Using $d'(\Theta_L(x),\Theta_L(y))=e^{-n}$ gives the uniform
comparison
\begin{equation}\label{eq:metric-comparison}
 m^{-2L}d'(\Theta_L(x),\Theta_L(y))^{L\log m}
 \le d(x,y)\le
 d'(\Theta_L(x),\Theta_L(y))^{L\log m}.
\end{equation}
Because $d'$ is an ultrametric, every positive power of it is
again an ultrametric.  Multiplying a metric by a fixed constant does not
change Hausdorff dimension, while replacing a metric by its $\alpha$th power
divides Hausdorff dimension by $\alpha$.  Hence
\[
 \dimH X_R^{[L]}(r,u)
 =\frac{\dimH\mathcal T^{(L)}_u}{L\log m}.
\]
Finally, $X_R^{[L]}$ is the finite union of the nonempty sets
$X_R^{[L]}(r,u)$.  Hausdorff dimension is stable under finite unions, so
maximizing over the extendable roots $u\in\mathcal E_L^\partial$ gives
\eqref{eq:block-dimension-identity}.
\end{proof}

\begin{proof}[Proof of Theorem~\ref{thm:arithmetic-tree}]
Equation \eqref{eq:mainA-identity} is Proposition~\ref{prop:block-recoding},
and \eqref{eq:mainA-error} follows from
Proposition~\ref{prop:periodic-restriction}.  Since
$X_R^{[2^r]}\subseteq X_R^{[2^{r+1}]}$, the dimensions
$\dimH X_R^{[2^r]}$ are nondecreasing in $r$.  Their distance from $\dimH X_R$ is at
most $2^{-r}$, so they converge to $\dimH X_R$.  Substituting
\eqref{eq:mainA-identity} gives \eqref{eq:mainA-limit}.
\end{proof}

\section{Proof of the tree-shift Hausdorff formula}\label{sec:directional-proof}

The proof separates the variational and probabilistic parts. We first relate the Collatz--Wielandt quantity of the geometric-mean operator to the variational class $\mathcal M_d$. For every probability measure on the tree-shift, we show that the lower limit of its normalized prefix entropies is bounded above by the mean entropy of some pair in $\mathcal M_d$. We then prove a breadth-first law of large numbers and the
corresponding asymptotic equipartition property for the optimizing
tree-indexed Markov measure.

\begin{lemma}\label{lem:common-state}
Suppose there is $o\in\mathcal S$ such that
\[
 A_i(a,o)=A_i(o,b)=1
 \qquad(a,b\in\mathcal S,\ 0\le i<d).
\]
Then $\mathcal G$ has a positive eigenpair $(\lambda,v)$.  Moreover, for every
$v>0$, the transition matrices $P_i^v$ are well defined and the average transition matrix $Q^v$ is
primitive.  In particular the hypotheses of
Theorem~\ref{thm:directional-dimension} are satisfied.
\end{lemma}

\begin{proof}
The condition $A_i(a,o)=1$ implies that every $A_i$ has no zero row.  Let
$z\ge0$ be nonzero.  Since $A_i(o,b)=1$ for every $b$, we have
$(A_i z)_o>0$ for each $i$, and hence $\mathcal G(z)_o>0$.  Applying
$\mathcal G$ once more and using $A_i(a,o)=1$ for every $a$ gives
$\mathcal G^2(z)>0$ coordinatewise.

Let
\[
 \Delta=\{z\ge0:\|z\|_1=1\}.
\]
The map
\[
 T(z)=\frac{\mathcal G(z)}{\|\mathcal G(z)\|_1}
\]
is continuous and well defined on $\Delta$, because
$\mathcal G(z)_o>0$ there.  Brouwer's fixed-point theorem gives
$v\in\Delta$ and $\lambda>0$ such that
$\mathcal G(v)=\lambda v$.  Applying $\mathcal G$ again gives
$\mathcal G^2(v)=\lambda^2v$; since $\mathcal G^2(v)>0$, it follows that
$v>0$.

For any $v>0$, the assumption $A_i(a,o)=1$ gives
$(A_i v)_a\ge v_o>0$, so the transition matrices $P_i^v$ are well defined.  Moreover,
$P_i^v(a,o)>0$ and $P_j^v(o,b)>0$ for all $a,b,i,j$.  Thus every entry of
$P_i^vP_j^v$ is positive.  Since
$(Q^v)^2=d^{-2}\sum_{i,j}P_i^vP_j^v$, we have $(Q^v)^2>0$ coordinatewise,
so $Q^v$ is primitive.
\end{proof}

\begin{lemma}[Entropy variational formula]\label{lem:entropy-cw}
Suppose that $v>0$ and $\lambda>0$ satisfy \eqref{eq:eigenvector}.  Then
\begin{equation}\label{eq:entropy-cw}
 \log\lambda
 =\log\rho(\mathcal G)
 =\max_{(\pi,P)\in\mathcal M_d}
 \frac1d\sum_{i=0}^{d-1}\sum_a\pi_a\mathrm H(P_i(a,\cdot)).
\end{equation}
\end{lemma}

\begin{proof}
We first identify the eigenvalue with the Collatz--Wielandt quantity.  Inserting
$v$ into \eqref{eq:rhoCW} gives $\rho(\mathcal G)\le\lambda$.  Conversely,
fix $z>0$ and choose the least $c>0$ such that $v\le cz$.  Equality holds at
some state $a$.  By monotonicity and homogeneity of $\mathcal G$,
\[
 \lambda v=\mathcal G(v)\le c\mathcal G(z),
\]
and the $a$th coordinate gives
\[
 \lambda\le\frac{\mathcal G(z)_a}{z_a}
 \le\max_b\frac{\mathcal G(z)_b}{z_b}.
\]
Taking the infimum over $z>0$ yields $\lambda=\rho(\mathcal G)$.

For a probability
row $p$ supported on the allowed entries of row $a$ of $A_i$, the log-sum
inequality gives
\begin{equation}\label{eq:log-sum}
 \mathrm H(p)
 \le\log(A_i v)_a-\sum_b p_b\log v_b,
\end{equation}
with equality for
\[
 p_b=\frac{A_i(a,b)v_b}{(A_i v)_a}.
\]
For $(\pi,P)\in\mathcal M_d$, apply \eqref{eq:log-sum} with $p=P_i(a,\cdot)$, multiply by $\pi_a/d$, sum over $a$ and $i$, and use \eqref{eq:stationarity}.  Then
\begin{align*}
 \frac1d\sum_{i,a}\pi_a\mathrm H(P_i(a,\cdot))
 &\le\frac1d\sum_{i,a}\pi_a\log(A_i v)_a-
 \sum_b\pi_b\log v_b\\
 &=\sum_a\pi_a\log\frac{\mathcal G(v)_a}{v_a}
 =\log\lambda.
\end{align*}
For the transition matrices $P_i^v$ in \eqref{eq:transition-matrices}, the stochastic
matrix $Q^v$ has at least one stationary distribution $\widehat\pi$.  The
pair $(\widehat\pi,P^v)$, where $P^v=(P_0^v,\ldots,P_{d-1}^v)$, lies in $\mathcal M_d$, and
equality holds in every row of \eqref{eq:log-sum}.
\end{proof}

\begin{lemma}[Reduction to the variational class $\mathcal M_d$]\label{lem:stationary-transition}
Assume that every $A_i$ has no zero row.  Let $\mu$ be a probability measure on
$\mathcal T_d(A_0,\ldots,A_{d-1})$, and let $Y_k$ be the coordinate at the
$k$th breadth-first vertex.  Put
\[
 h_*(\mu)=\liminf_{N\to\infty}\frac1N
 \mathrm H_\mu(Y_1,\ldots,Y_N).
\]
Then there exists $(\pi,P)\in\mathcal M_d$ such that
\[
 \frac1d\sum_{i=0}^{d-1}\sum_a
 \pi_a\mathrm H(P_i(a,\cdot))\ge h_*(\mu).
\]
\end{lemma}

\begin{proof}
Let $W_n=1+d+\cdots+d^{n-1}$, the number of vertices in the first $n$
levels.  For $0\le i<d$ and $n\ge1$, define the averaged joint law
\[
 J_{i,n}=\frac1{W_n}\sum_{k=1}^{W_n}
 \mathcal L_\mu(Y_k,Y_{\chi_i(k)}),
\]
and let
\[
 p_n=\frac1{W_n}\sum_{k=1}^{W_n}\mathcal L_\mu(Y_k)
\]
be their common first marginal.  Write $q_{i,n}$ for the second marginal of
$J_{i,n}$.

Order the coordinates in breadth-first order.  By the entropy chain rule,
and because conditioning on the whole past can only reduce conditional
entropy,
\[
 \mathrm H_\mu(Y_1,\ldots,Y_{W_{n+1}})
 \le \mathrm H_\mu(Y_1)
 +\sum_{i=0}^{d-1}\sum_{k=1}^{W_n}
 \mathrm H_\mu(Y_{\chi_i(k)}\mid Y_k).
\]
For a joint law $J$ with first marginal $p$, write
$\mathrm H(J\mid p)=\mathrm H(J)-\mathrm H(p)$.  Conditional entropy is
concave as a function of the joint law, so averaging over $k$ gives
\begin{equation}\label{eq:entropy-upper}
 \mathrm H_\mu(Y_1,\ldots,Y_{W_{n+1}})
 \le \log|\mathcal S|
 +W_n\sum_{i=0}^{d-1}\mathrm H(J_{i,n}\mid p_n).
\end{equation}
Write $H_N=\mathrm H_\mu(Y_1,\ldots,Y_N)$. Divide \eqref{eq:entropy-upper} by $W_{n+1}=1+dW_n$. Since $dW_n/W_{n+1}\to1$ and the root contribution tends to zero, taking lower limits gives
\begin{equation}\label{eq:edge-entropy-liminf}
\begin{aligned}
 h_*(\mu)&\le\liminf_{n\to\infty}\frac{H_{W_{n+1}}}{W_{n+1}}\\
 &\le\liminf_{n\to\infty}\frac1d\sum_{i=0}^{d-1}\mathrm H(J_{i,n}\mid p_n).
\end{aligned}
\end{equation}
The first inequality holds because $W_{n+1}\to\infty$, so the lower limit is taken along a subsequence of prefix lengths.

We next recover stationarity.  The $dW_n$ children of the first $W_n$
parents are exactly the vertices $2,\ldots,W_{n+1}$.  If $\eta$ denotes the
law of the root, then
\begin{equation}\label{eq:child-parent-relation}
 \frac1d\sum_{i=0}^{d-1}q_{i,n}
 =\frac{W_{n+1}p_{n+1}-\eta}{W_{n+1}-1}.
\end{equation}
Hence
\[
 \left\|\frac1d\sum_iq_{i,n}-p_{n+1}\right\|_1
 \le \frac{2}{W_{n+1}-1}.
\]
For $N\ge1$ set
\[
 \overline J_{i,N}=\frac1N\sum_{n=1}^N J_{i,n},
 \qquad
 \overline p_N=\frac1N\sum_{n=1}^N p_n.
\]
The first marginal of each $\overline J_{i,N}$ is $\overline p_N$.  By
\eqref{eq:child-parent-relation}, the average of their second marginals
differs from $N^{-1}\sum_{n=1}^Np_{n+1}$ by $o(1)$, while
\[
 \frac1N\sum_{n=1}^Np_{n+1}-\overline p_N
 =\frac{p_{N+1}-p_1}{N}\longrightarrow0.
\]
Thus the averaged second marginal differs from $\overline p_N$ by $o(1)$.

The relevant probability simplices are compact.  Passing to a subsequence,
assume
\[
 \overline p_N\to\pi,
 \qquad
 \overline J_{i,N}\to E_i\quad(0\le i<d).
\]
Each $E_i$ is supported on the allowed edges of $A_i$, because every
$J_{i,n}$ is.  Each $E_i$ has first marginal $\pi$. If $q_i$ is its second marginal, then $d^{-1}\sum_i q_i=\pi$ by \eqref{eq:child-parent-relation} and the preceding Ces\`aro averaging argument.  On a row with $\pi_a>0$, define
$P_i(a,b)=E_i(a,b)/\pi_a$.  If $\pi_a=0$, choose any stochastic row supported
on row $a$ of $A_i$; this is possible because every $A_i$ has no zero row
by assumption. The definition gives $\pi P_i=q_i$, including when some rows have zero mass. Hence $\pi(d^{-1}\sum_i P_i)=\pi$, so $(\pi,P)\in\mathcal M_d$.

Finally, concavity of conditional entropy gives
\[
 \frac1d\sum_i
 \mathrm H(\overline J_{i,N}\mid\overline p_N)
 \ge \frac1N\sum_{n=1}^N
 \frac1d\sum_i\mathrm H(J_{i,n}\mid p_n).
\]
By \eqref{eq:edge-entropy-liminf}, the liminf of the right-hand side is at
least $h_*(\mu)$.  Thus the same lower bound holds along the convergent
subsequence chosen above.  Since
$\mathrm H(J\mid p)=\mathrm H(J)-\mathrm H(p)$, conditional entropy is
continuous on the finite probability simplex.  Passing to the limit yields
\[
 \frac1d\sum_i\mathrm H(E_i\mid\pi)
 =\frac1d\sum_{i,a}\pi_a\mathrm H(P_i(a,\cdot))
 \ge h_*(\mu),
\]
as required.
\end{proof}

\begin{lemma}[Law of large numbers]\label{lem:bfs-lln}
Let $P_0,\ldots,P_{d-1}$ be stochastic matrices and put
$Q=d^{-1}\sum_iP_i$.  Suppose $Q$ is primitive with stationary distribution $\pi$.
Construct the tree-indexed Markov chain in breadth-first order. Start with an
arbitrary root law. At each subsequent vertex, given all earlier labels,
draw its state from the directional transition row prescribed by its already
labelled parent. The successive draws may be implemented with fresh independent uniform random variables. If $Y_k$ is the state at breadth-first vertex $k$, then, almost surely, the following limits hold simultaneously for all $a,b\in\mathcal S$ and $0\le i<d$.
\begin{align}
 \frac1n\sum_{j=1}^n\mathbf 1_{\{Y_j=a\}}&\longrightarrow\pi_a,
 \label{eq:state-lln}\\
 \frac1n\sum_{\chi_i(k)\le n}
 \mathbf 1_{\{Y_k=a,Y_{\chi_i(k)}=b\}}
 &\longrightarrow\frac1d\pi_aP_i(a,b).
 \label{eq:edge-lln}
\end{align}
The conclusion is independent of the initial distribution at the root.
\end{lemma}

\begin{proof}
Let $\mathfrak F_n=\sigma(Y_1,\ldots,Y_n)$.  Every non-root vertex has a
unique representation
$j=\chi_{\tau(j)}(p(j))$, where $p(j)<j$ is its parent and
$\tau(j)\in\{0,\ldots,d-1\}$ is its direction. The construction gives
\[
 \mathbb P(Y_j=a\mid\mathfrak F_{j-1})
 =P_{\tau(j)}(Y_{p(j)},a)
 \qquad(j\ge2,\ a\in\mathcal S).
\]
In particular, the conditioning includes the labels of all earlier vertices,
not just the parent and the earlier children of that parent. For a fixed state
$a$, set
\[
 D_j^a=\mathbf 1_{\{Y_j=a\}}
 -P_{\tau(j)}(Y_{p(j)},a),\qquad j\ge2.
\]
Then $\mathbb E[D_j^a\mid\mathfrak F_{j-1}]=0$ and $|D_j^a|\le1$.
Azuma's inequality therefore gives, for every $\varepsilon>0$,
\[
 \mathbb P\left(\left|\sum_{j=2}^nD_j^a\right|>\varepsilon n\right)
 \le 2e^{-c_\varepsilon n}.
\]
The right-hand side is summable, so Borel--Cantelli yields
\begin{equation}\label{eq:vertex-martingale}
 \sum_{j=2}^nD_j^a=o(n)
 \qquad\text{almost surely.}
\end{equation}

Let $\nu_n$ be the empirical distribution of $Y_1,\ldots,Y_n$ and put
$r_n=\lfloor(n-1)/d\rfloor$.  The children of the first $r_n$ parents are
exactly the vertices $2,\ldots,dr_n+1$; at most $d-1$ additional vertices
occur among the first $n$ vertices. Apply \eqref{eq:vertex-martingale} at $dr_n+1$ and group the complete child families by parent. Then
\[
 \sum_{j=2}^{dr_n+1}P_{\tau(j)}(Y_{p(j)},a)=d\sum_{k=1}^{r_n} Q(Y_k,a).
\]
The root and the remaining vertices contribute at most $d$ to the count. Consequently, coordinatewise,
\[
 n\nu_n-d r_n\nu_{r_n}Q=o(n).
\]
Since $dr_n/n\to1$,
\begin{equation}\label{eq:empirical-recursion}
 \nu_n-\nu_{r_n}Q\longrightarrow0
\end{equation}
almost surely in total variation.

Since $Q$ is primitive, choose $p\ge1$ such that $Q^p>0$. Put $\gamma_b=\min_a (Q^p)_{ab}$ and $\theta=1-\sum_b\gamma_b$. Then $0\le\theta<1$. Subtracting $\gamma_b$ from the $b$th entry of every row of $Q^p$ gives a nonnegative matrix with row sums $\theta$. Since $(\alpha-\beta)\one=0$ for probability rows $\alpha,\beta$, the common row cancels and the triangle inequality gives
\[
 \|(\alpha-\beta)Q^p\|_1\le\theta\|\alpha-\beta\|_1.
\]  Iterating \eqref{eq:empirical-recursion} a fixed
number $p$ of times gives
\[
 \nu_n-\nu_{r_n^{(p)}}Q^p\longrightarrow0,
\]
where $r_n^{(p)}$ is the $p$-fold iterate of $n\mapsto r_n$. For fixed $p$, $r_n^{(p)}\to\infty$ as $n\to\infty$. Therefore $\limsup_{n\to\infty}\|\nu_{r_n^{(p)}}-\pi\|_1\le\limsup_{n\to\infty}\|\nu_n-\pi\|_1$. Since $\pi Q^p=\pi$, the contraction estimate gives
\[
 \limsup_{n\to\infty}\|\nu_n-\pi\|_1
 \le \theta
 \limsup_{n\to\infty}\|\nu_n-\pi\|_1.
\]
The limsup is finite and $\theta<1$, hence it is zero.  This proves
\eqref{eq:state-lln}.  The argument did not use the initial law at the root.

For the edge frequencies fix $i,a,b$.  Let
$K_i(n)=\max(\{k\ge1:\chi_i(k)\le n\}\cup\{0\})$, so $K_i(n)=n/d+O(1)$ and $K_i(n)\ge1$ for all large $n$.  The variables
\[
 E_k^{i,a,b}
 =\mathbf 1_{\{Y_k=a\}}
 \bigl(\mathbf 1_{\{Y_{\chi_i(k)}=b\}}-P_i(a,b)\bigr),
 \qquad 1\le k\le K_i(n),
\]
are measurable with respect to $\mathfrak F_{\chi_i(k)}$ and have conditional
expectation zero given $\mathfrak F_{\chi_i(k)-1}$.  Since
$\chi_i(k-1)\le\chi_i(k)-1$ for $k\ge2$, the tower property gives a martingale
difference sequence for the filtration $(\mathfrak F_{\chi_i(k)})_{k\ge1}$,
with the initial sigma-algebra $\mathfrak F_1$.  Each difference is bounded
in absolute value by one.
The same Azuma--Borel--Cantelli argument gives
\[
 \sum_{k=1}^{K_i(n)}E_k^{i,a,b}=o(n)
 \qquad\text{almost surely.}
\]
Using \eqref{eq:state-lln} for the first $K_i(n)$ parents,
\begin{align*}
 \frac1n\sum_{\chi_i(k)\le n}
 \mathbf 1_{\{Y_k=a,Y_{\chi_i(k)}=b\}}
 &=\frac{K_i(n)}n
 \left(\frac1{K_i(n)}\sum_{k=1}^{K_i(n)}\mathbf 1_{\{Y_k=a\}}\right)
 P_i(a,b)+o(1)\\
 &\longrightarrow \frac1d\pi_aP_i(a,b).
\end{align*}
This proves \eqref{eq:edge-lln}.
\end{proof}

\begin{lemma}[Asymptotic equipartition property]\label{lem:aep}
Let $P_0,\ldots,P_{d-1}$ be stochastic matrices and put
$Q=d^{-1}\sum_iP_i$.  Suppose that $Q$ is primitive, with stationary
distribution $\pi$.  For any initial distribution $\eta$ at the root, let
$\mu_\eta$ be the corresponding tree-indexed Markov measure.  Then for
$\mu_\eta$-almost every $Y$,
\begin{equation}\label{eq:aep}
 \lim_{n\to\infty}-\frac1n
 \log\mu_\eta([Y_1\cdots Y_n])
 =\frac1d\sum_{i=0}^{d-1}\sum_a
 \pi_a\mathrm H(P_i(a,\cdot)).
\end{equation}
\end{lemma}

\begin{proof}
For a sampled configuration $Y$, the cylinder likelihood is
\[
 \mu_\eta([Y_1\cdots Y_n])
 =\eta_{Y_1}
 \prod_{\substack{k\ge1,\ 0\le i<d\\\chi_i(k)\le n}}P_i(Y_k,Y_{\chi_i(k)}).
\]
Almost surely, $\eta_{Y_1}>0$ and every realized transition has positive probability. Indeed, the sampling rule assigns probability zero to a zero-probability root or transition, and there are only countably many edges. Since the state set is
finite, the set of positive transition probabilities among the $P_i$ is
finite and therefore has a positive minimum.  Thus all logarithms that occur
along a sampled configuration are uniformly bounded in absolute value.
Taking logarithms, dividing by $n$, and applying the edge-frequency limit
\eqref{eq:edge-lln} gives
\begin{align*}
 -\frac1n\log\mu_\eta([Y_1\cdots Y_n])
 &=-\frac1n\log\eta_{Y_1}
 -\frac1n\sum_{\substack{i,a,b\\P_i(a,b)>0}}
 N_n(i,a,b)\log P_i(a,b)\\
 &\longrightarrow
 -\frac1d\sum_{\substack{i,a,b\\P_i(a,b)>0}}\pi_aP_i(a,b)\log P_i(a,b),
\end{align*}
where $N_n(i,a,b)$ counts the direction-$i$ edges of type $a\to b$ among the
first $n$ vertices.  The last expression is exactly the right-hand side of
\eqref{eq:aep}, with the convention $0\log0=0$.
\end{proof}

\begin{proof}[Proof of Theorem~\ref{thm:directional-dimension}]
We first prove the upper bound.  The positive eigenpair in
\eqref{eq:eigenvector} implies $(A_i v)_a>0$ for every $a$ and $i$; in
particular every $A_i$ has no zero row.  Lemma~\ref{lem:entropy-cw} shows that
$\log\lambda=\log\rho(\mathcal G)\ge0$.  Hence the upper bound is immediate
if the Hausdorff dimension is zero.  Otherwise fix
\[
 0<s<\dimH\mathcal T_d(A_0,\ldots,A_{d-1}).
\]
The tree-shift is compact, since it is a
closed subset of the one-sided full shift on the finite alphabet
$\mathcal S$.  By Frostman's lemma for compact metric spaces \cite[Theorem~8.17]{Mattila1995}, there is a nonzero finite measure on the tree-shift with an $s$-dimensional bound on sets of sufficiently small diameter. Normalize it to a probability measure $\mu$. Since a prefix cylinder of length $N$ has diameter at most $e^{-N}$, there is a constant $C<\infty$ such that its mass is at most $Ce^{-sN}$ for all sufficiently large $N$. Increasing $C$ gives the same estimate for the remaining lengths.  If
$\mathcal P_N$ denotes the partition into length-$N$ prefix cylinders, then
\[
 \mathrm H_\mu(Y_1,\ldots,Y_N)
 =\mathrm H_\mu(\mathcal P_N)
 \ge -\log\max_{[w]\in\mathcal P_N}\mu([w])
 \ge sN-\log C.
\]
Hence $h_*(\mu)\ge s$.  Lemma~\ref{lem:stationary-transition} produces a pair
$(\pi,P)\in\mathcal M_d$ whose entropy value is at least $s$, and
Lemma~\ref{lem:entropy-cw} gives
\[
 s\le\log\lambda=\log\rho(\mathcal G).
\]
Letting $s$ increase to the Hausdorff dimension yields
\[
 \dimH\mathcal T_d(A_0,\ldots,A_{d-1})
 \le\log\lambda.
\]

For the reverse inequality, take the optimizing transition matrices $P_i^v$ from
\eqref{eq:transition-matrices}.  Their average transition matrix $Q^v$ is primitive by
assumption; let $\widehat\pi$ be its stationary distribution and let
$\widehat\mu$ be the tree-indexed Markov measure with root law
$\widehat\pi$.  Lemmas~\ref{lem:entropy-cw} and~\ref{lem:aep} give, for
$\widehat\mu$-almost every $Y$,
\[
 \lim_{N\to\infty}-\frac1N
 \log\widehat\mu([Y_1\cdots Y_N])
 =\log\lambda.
\]
If $\lambda=1$, start the same chain with deterministic root law
$\delta_a$ for each $a\in\mathcal S$. Every transition is supported on
the allowed edges, so each root cylinder supports the corresponding
probability measure and is nonempty. The upper bound already proved is zero,
and therefore both the whole tree-shift and every root cylinder have dimension
zero. This proves the theorem when $\lambda=1$. Now assume
$\log\lambda>0$ and fix $0<\varepsilon<\log\lambda$.  By the preceding
limit, for $\widehat\mu$-almost every $Y$ there is $N_0(Y)$ such that
\[
 \widehat\mu([Y_1\cdots Y_N])
 \le e^{-(\log\lambda-\varepsilon)N}
 \qquad(N\ge N_0(Y)).
\]
For $q\ge1$, let $E_q$ be the set of points for which this estimate holds for
every $N\ge q$.  Since $\bigcup_qE_q$ has full measure, some $E_q$ has
positive $\widehat\mu$-measure.  Normalize the restriction of
$\widehat\mu$ to $E_q$ and call the resulting probability measure $\nu$.
For $Y\in E_q$ and $N\ge q$,
\[
 \nu([Y_1\cdots Y_N])
 \le \widehat\mu(E_q)^{-1}
 e^{-(\log\lambda-\varepsilon)N}.
\]
For $0<r\le1$, choose $N\ge0$ with $e^{-(N+1)}<r\le e^{-N}$.
The closed ball of radius $r$ is contained in the length-$N$ cylinder, and
$e^{-N}<er$.  Thus the cylinder estimate implies the ball estimate, after
multiplying its constant by at most $e^{\log\lambda-\varepsilon}$ and
increasing it to cover the finitely many scales $N<q$.  We obtain
\[
 \nu(B(Y,r))\le C_\varepsilon r^{\log\lambda-\varepsilon}
 \qquad(Y\in E_q,\ 0<r\le1).
\]
The mass-distribution principle therefore gives
$\dimH E_q\ge\log\lambda-\varepsilon$.  Hence
\[
 \dimH\mathcal T_d(A_0,\ldots,A_{d-1})
 \ge\dimH E_q\ge\log\lambda-\varepsilon.
\]
Since this holds for every $0<\varepsilon<\log\lambda$, letting
$\varepsilon\downarrow0$ gives the claimed lower bound
$\dimH\mathcal T_d(A_0,\ldots,A_{d-1})\ge\log\lambda$.
Together with the upper bound and Lemma~\ref{lem:entropy-cw}, this proves \eqref{eq:mainB} in full.

It remains to consider root cylinders.  Fix any state $a\in\mathcal S$ and
use the same transition matrices $P_i^v$ with deterministic root law $\delta_a$.  The positive eigenpair guarantees that
the transition matrices are well defined and supported on the allowed edges, so
the resulting measure is supported on that root cylinder.  Lemma~\ref{lem:aep}
applies to the deterministic initial law and gives the same cylinder-mass
exponent $\log\lambda$.  Repeating the preceding restriction and
mass-distribution argument inside this root cylinder gives Hausdorff dimension
at least $\log\lambda$; the opposite inequality follows from inclusion in
the whole tree-shift.  Thus every root cylinder is nonempty and has the same Hausdorff dimension.
\end{proof}

\begin{proof}[Proof of Corollary~\ref{cor:block-length}]
By Theorem~\ref{thm:directional-dimension}, every root cylinder of the block
tree has dimension $\log\lambda_L$.  Hence
$D_L=\log\lambda_L$.  Substitution into
\eqref{eq:mainA-error} gives \eqref{eq:block-length-bracket}.
\end{proof}

\section{Conclusion}\label{sec:conclusion}

The identity \eqref{eq:block-identity} is the key observation of the paper.
After blocking, multiplication by $2$ becomes the binary branching
$k\mapsto2k,2k+1$.  The successor constraints inside a block become part of
the finite state, while only the interaction between adjacent blocks remains
at the boundary.  Fixing one residue class removes this boundary interaction
at density $1/L$.  The resulting system is a finite union of sets indexed by boundary data,
and each such set is represented exactly by a root cylinder of a finite Markov
tree-shift with direction-dependent transitions.

The Hausdorff dimension of the finite tree model is then an intrinsic tree
problem.  In breadth-first order the child directions have equal asymptotic
density, which is reflected by the geometric mean in \eqref{eq:G}.  When the geometric-mean operator has a positive eigenpair and the averaged
transition matrix induced by its eigenvector is primitive, the entropy
identity and the breadth-first law of large numbers give the dimension
formula of Theorem~\ref{thm:directional-dimension}. The arithmetic
approximation in Theorem~\ref{thm:arithmetic-tree} uses the replacement
property and does not require these spectral hypotheses. At scales where the
spectral hypotheses also hold, Corollary~\ref{cor:block-length} evaluates
the finite-model term in that approximation.

The error bound $1/L$ comes from discarding boundary information by
fixing one residue class.  It therefore gives a convergence estimate rather than a fast numerical
approximation.  Retaining boundary information instead of
fixing it is a natural direction for obtaining sharper bounds at finite block lengths.

\appendix

\section{Odd block lengths}\label{app:odd-blocks}

The main text uses even block lengths because the dyadic subsequence already
recovers $\dimH X_R$ and gives the cleanest presentation.  The same recoding is available for every $L\ge2$ after recording a
deterministic block type.

Use the index sets $I_{L,i}$ and $J_{L,i}$ in \eqref{eq:block-index-sets}.
If $L$ is even, then $J_{L,0}=J_{L,1}=\{0,2,\ldots,L-2\}$.  If $L$ is odd,
then
\[
 J_{L,0}=\{0,2,\ldots,L-1\},\qquad
 J_{L,1}=\{1,3,\ldots,L-2\}.
\]
For $\varepsilon\in\{0,1\}$ define
\[
 \mathcal E_{L,\varepsilon}
 =\left\{u\in\A^L:
 \begin{array}{l}
 u_0=\ast,\quad
 (\widetilde u_s,\widetilde u_{s+1})\in\mathcal P_R\quad(0\le s<L),\\
 u_t\in\mathcal Q_R\quad(t\in J_{L,\varepsilon})
 \end{array}\right\}.
\]
The type of the block $U_k$ is $k\bmod2$.  On the disjoint state set
\[
 \widehat{\mathcal S}_L
 =\bigl(\{0\}\times\mathcal E_{L,0}\bigr)
 \sqcup
 \bigl(\{1\}\times\mathcal E_{L,1}\bigr)
\]
define
\begin{equation}\label{eq:odd-tagged-matrices}
 \widehat A_i^{(L)}\bigl((\varepsilon,u),(\varepsilon',v)\bigr)
 =\mathbf 1_{\{\varepsilon'=i\}}
 \prod_{s\in I_{L,i}}
 \mathbf 1_R\bigl(\widetilde u_s,\widetilde u_{s+1},v_{2s-iL}\bigr).
\end{equation}
The child tag is therefore deterministic: the left child has type $0$ and
the right child has type $1$.  Let $\widehat{\mathcal T}^{(L)}$ be the subset of the binary Markov tree-shift $\mathcal T_2(\widehat A_0^{(L)},\widehat A_1^{(L)})$ consisting of configurations whose root has tag $1$. It is a union of root cylinders of the full tree-shift.

For $r=(r_1,\ldots,r_{L-1})\in\A^{L-1}$ and
$u\in\mathcal E_{L,1}$, use the concatenation $ru$ in \eqref{eq:boundary-word}
and retain only those pairs for which
$((ru)_k,(ru)_{k+1},(ru)_{2k})\in R$ for $1\le k<L$.  Let $\widehat{\mathcal E}_L^\partial$ be the set of
root blocks that occur in such a pair and extend to a point of
$\widehat{\mathcal T}^{(L)}$.  For such a block $u$, let
$\widehat{\mathcal T}^{(L)}_u$ denote the root cylinder with root state
$(1,u)$. Whenever $\widehat{\mathcal E}_L^\partial$ is nonempty, define
\[
 \widehat D_L
 =\max_{u\in\widehat{\mathcal E}_L^\partial}
   \dimH\widehat{\mathcal T}^{(L)}_u.
\]

\begin{proposition}[Block recoding for arbitrary block lengths]\label{prop:odd-recoding}
Let $L\ge2$ and assume $X_R^{[L]}\ne\varnothing$.  Then
\[
 \dimH X_R^{[L]}
 =\frac{\widehat D_L}{L\log m}.
\]
When $L$ is even, the two state alphabets coincide and the deterministic tags
may be omitted.
\end{proposition}

\begin{proof}
For even $L$ the dimension identity is Proposition~\ref{prop:block-recoding}
(the deterministic tags do not change the metric), so it remains to consider
odd $L$.

Let $x\in X_R^{[L]}$ and take $U_k$ in \eqref{eq:tail-block}.  Attach to $U_k$ the tag
$\varepsilon=k\bmod2$.  A coordinate $(U_k)_t=x_{Lk+t}$ can occur as a third
coordinate $x_{2n}$ if and only if $Lk+t$ is even.  Since $L$ is odd, this is
equivalent to $t\equiv k\pmod2$, hence exactly to
$t\in J_{L,\varepsilon}$.  The same argument as in the proof of
Proposition~\ref{prop:block-recoding} therefore shows that
$U_k\in\mathcal E_{L,\varepsilon}$.

For $n\ge L$, write $n=Lk+s$ with $k\ge1$ and $0\le s<L$, and let $i\in\{0,1\}$ be the unique
index such that $s\in I_{L,i}$.  Then
\[
 2n=L(2k+i)+(2s-iL).
\]
The block containing $x_{2n}$ is $U_{2k+i}$, whose tag is
$(2k+i)\bmod2=i$, and its relevant coordinate is $2s-iL$.  Hence the factor indexed by $s$ in \eqref{eq:odd-tagged-matrices} equals one precisely when the relation at $n$ holds.  As $s$ ranges from $0$ to $L-1$, these
factors account for all relations with initial index at least $L$.  Thus the
tagged block sequence belongs to $\widehat{\mathcal T}^{(L)}$ and has root tag
$1$, because the first tail block is $U_1$.

Conversely, choose $u\in\widehat{\mathcal E}_L^\partial$ and $r\in\A^{L-1}$ such that
\[
 ((ru)_k,(ru)_{k+1},(ru)_{2k})\in R\qquad(1\le k<L).
\]
Take any point of the root cylinder $\widehat{\mathcal T}^{(L)}_u$.  Read the successive tree
labels as the disjoint half-open blocks $U_1,U_2,\ldots$ and define
$x_j=r_j$ for $1\le j<L$ and
$x_{Lk+t}=(U_k)_t$ for $k\ge1$ and $0\le t<L$.  The deterministic tags ensure
that the block at vertex $k$ has type $k\bmod2$. Since each block starts with $\ast$, the reconstructed sequence satisfies the periodic restriction. The compatibility of the chosen pair $(r,u)$ gives all defining relations with initial index below $L$, while
\eqref{eq:odd-tagged-matrices} and the displayed identity above give every
relation with initial index at least $L$.  Hence the reconstruction belongs
to $X_R^{[L]}$.  The two constructions are inverse for each fixed choice of boundary data.

The metric comparison is identical to \eqref{eq:metric-comparison}: if the
tree images agree on their first $n$ labels and differ at the next one, then
\[
 L(n+1)-1\le\ell(x,y)<L(n+2).
\]
Thus, for each fixed choice of boundary data, the Hausdorff dimension is
\[
 \frac{\dimH\widehat{\mathcal T}^{(L)}_u}{L\log m}.
\]
There are only finitely many choices of boundary data, so taking the maximum gives the stated identity.
\end{proof}

\begin{corollary}\label{cor:arbitrary-L}
Assume that $R\ne\varnothing$ and that $\ast$ satisfies the replacement
property.  Then, for every $L\ge2$,
\[
 0\le\dimH X_R-\frac{\widehat D_L}{L\log m}\le\frac1L.
\]
\end{corollary}

\begin{proof}
Combine Proposition~\ref{prop:odd-recoding} with
Proposition~\ref{prop:periodic-restriction}.
\end{proof}

\section{\texorpdfstring{Computer-assisted enclosures for the forbidden-$111$ example}{Computer-assisted enclosures for the forbidden-111 example}}\label{app:intro-numerical}
\label{app:R111-computation}

For the system in Example~\ref{ex:R111-L4}, use $\mathcal G_L$ from
Corollary~\ref{cor:block-length} and put
\[
 \lambda_L=\rho(\mathcal G_L),\qquad
 d_L=\frac{\log\lambda_L}{L\log2}.
\]
Every even-$L$ block state is a
binary word $u=(0,u_1,\ldots,u_{L-1})$.  If
$\widetilde u_s=\widetilde u_{s+1}=1$, the forbidden triple forces the corresponding even
coordinate of the appropriate child block to be $0$.  For a positive integer
weight vector $w=(w_u)$, let $S_i(u)$ be the sum of $w_v$ over all child
states $v$ satisfying the zero restrictions imposed by $u$ in direction
$i$.  Then
\[
 \mathcal G_L(w)_u=\sqrt{S_0(u)S_1(u)}.
\]
The all-zero state satisfies the condition of
Lemma~\ref{lem:common-state}, so that lemma supplies a positive eigenpair;
Lemma~\ref{lem:entropy-cw} identifies its eigenvalue with $\lambda_L$.
Put
\[
 \alpha(w)=\min_u\frac{\sqrt{S_0(u)S_1(u)}}{w_u},\qquad
 \beta(w)=\max_u\frac{\sqrt{S_0(u)S_1(u)}}{w_u}.
\]
Then $\alpha(w)w\le\mathcal G_L(w)\le\beta(w)w$ coordinatewise.
Let $v>0$ satisfy $\mathcal G_L(v)=\lambda_Lv$.  To prove the upper bound,
choose the least $c>0$ such that $v\le cw$, and choose a state $u$ with
$v_u=cw_u$.  Monotonicity and homogeneity give
\[
 \lambda_Lv=\mathcal G_L(v)\le c\mathcal G_L(w)\le c\beta(w)w,
\]
so the $u$th coordinate yields $\lambda_L\le\beta(w)$.  For the lower bound,
choose the least $c>0$ such that $w\le cv$, with equality at some state $u$.
Then
\[
 \alpha(w)w\le\mathcal G_L(w)\le c\mathcal G_L(v)=c\lambda_Lv,
\]
and the equality $w_u=cv_u$ gives $\alpha(w)\le\lambda_L$.  Hence
\begin{equation}\label{eq:appendix-CW-certificate}
 \alpha(w)\le\lambda_L\le\beta(w).
\end{equation}
For rational endpoints $0<a\le b$, it suffices to verify
\[
 a^2 w_u^2\le S_0(u)S_1(u)\le b^2 w_u^2\qquad(u\in\mathcal E_L).
\]
These inequalities give $a\le\alpha(w)\le\lambda_L\le\beta(w)\le b$. Clearing denominators leaves only integer comparisons, so the bounds can be verified exactly. The endpoints below are rational numbers.

For $L=8$ and $L=16$ the certificates give
\[
 93.187169594680682
 \le \lambda_8
 \le 93.187169594860980
\]
and
\[
 14730.889339337347
 \le \lambda_{16}
 \le 14730.889339337501.
\]
Both enclosures satisfy the integer comparisons just described.  By
monotonicity of the logarithm and Corollary~\ref{cor:block-length}, the
$L=16$ certificate gives the rigorous bound
\[
 \frac{\log(14730.889339337347)}{16\log2}
 \le \dimH X_{R_{111}}
 \le
 \frac{\log(14730.889339337501)}{16\log2}+\frac1{16}.
\]
Taking outward rational bounds for the logarithms yields the decimal
enclosure
\[
 0.865409806970848
 < \dimH X_{R_{111}}
 < 0.927909806970850.
\]
The lower decimal was rounded downward and the upper decimal upward.
For example, the verifier uses the expansion
\(
 \log x=2\sum_{j\ge0}t^{2j+1}/(2j+1)
\)
with $t=(x-1)/(x+1)$, after reducing by powers of two to $1\le x\le2$.
The remainder after the first $N$ terms lies between zero and
$2t^{2N+1}/((2N+1)(1-t^2))$. Rational bounds for both the numerator and
denominator then give the displayed outward enclosure.  For comparison, the following table gives $d_L$ and $d_L+1/L$ rounded to ten decimal places. The rigorous outward bounds for $L=16$ are given above.
\begin{center}
\footnotesize
\begin{tabular}{@{}rccc@{}}
\toprule
$L$ & states & $d_L$ & $d_L+L^{-1}$\\
\midrule
$4$ & $8$ & $0.7249921567$ & $0.9749921567$\\
$8$ & $128$ & $0.8177574284$ & $0.9427574284$\\
$16$ & $32768$ & $0.8654098070$ & $0.9279098070$\\
\bottomrule
\end{tabular}
\end{center}
The state space grows exponentially in $L$, while the a priori error bound from
periodic restriction is only $1/L$.  These computations therefore support the
usefulness of the tree models obtained from the block decomposition, but they
also show why a sharper numerical method should retain, rather than discard,
boundary information.

\section{Acknowledgment}
Ban is partially supported by the National Science and Technology Council, ROC (Contract No. NSTC 114-2115-M-004-003-MY2). Lai is partially supported by the National Science and Technology Council, ROC (Contract No. NSTC 114-2115-M-182-003-MY3). All authors thank the National Center for Theoretical Sciences for partial support.

\section*{Declarations}

\noindent\textbf{Competing interests.} The authors declare no competing interests.

\noindent\textbf{Data availability.} No external datasets were used in this study. The numerical results were obtained from the finite matrices defined in the paper. The integer certificates and verification code are available from the authors upon reasonable request.

\noindent\textbf{Declaration of AI use.} ChatGPT (OpenAI) was used to assist with the organization and language editing of the manuscript and the review of mathematical arguments, as well as the preparation and checking of numerical verification code. The authors take full responsibility for the content of this article.

\end{document}